\documentclass[12pt]{amsart}
\usepackage{amsmath,amssymb}
\usepackage[colorlinks=true, linkcolor=black, citecolor=black, urlcolor=black]{hyperref}
\usepackage{tikz}
\usepackage{nicematrix}

\usepackage[margin=1in]{geometry}
\usepackage{times}

\newcommand{\CC}{\mathbb{C}}

\newcommand{\ZZ}{\mathbb{Z}}

\newcommand{\Fl}{\mathrm{Fl}}
\newcommand{\Gr}{\mathrm{Gr}}

\newcommand{\br}{\mathbf{r}}
\newcommand{\bk}{\mathbf{k}}
\newcommand{\dd}{\mathbf{d}}
\newcommand{\bq}{\mathbf{q}}
\newcommand{\Sch}{\mathfrak{S}}
\newcommand{\be}{\mathbf{e}}
\newcommand{\Xk}{X_{\bk}}

\newcommand{\HH}{\mathrm{H}}
\newcommand{\QH}{\mathrm{QH}}
\newcommand{\cq}{\check{q}}
\newcommand{\Id}{\mathrm{Id}}

\newtheorem{thm}{Theorem}

\newtheorem{theorem}{Theorem}[section]
\newtheorem{lemma}[theorem]{Lemma}
\newtheorem{proposition}[theorem]{Proposition}
\newtheorem{corollary}[theorem]{Corollary}

\theoremstyle{definition}
\newtheorem{remark}[theorem]{Remark}
\newtheorem{example}[theorem]{Example}

\title{Quantum cohomology of quiver Schubert varieties}

\newcommand{\pt}{T}
\newcommand{\et}{t}

\author[L.~Chen]{L.~Chen}
\address{Linda Chen \newline \indent Department of Mathematics and Statistics, Swarthmore College, Swarthmore, PA 19081}
\email{lchen@swarthmore.edu}

\author[E.~Kalashnikov]{E.~Kalashnikov}
\address{Elana Kalashnikov \newline \indent  Department of Pure Mathematics, University of Waterloo,
Waterloo, Canada N2L 3G1}
\email{e2kalash@uwaterloo.ca}

\thanks{LC was supported by a Simons Fellowship in Mathematics. EK is supported by an NSERC Discovery Grant.}

\begin{document}

\begin{abstract}
We establish a Borel-type presentation of the equivariant quantum cohomology ring of \emph{quiver Schubert varieties}, a family of smooth
Schubert varieties in partial flag varieties that can be realized as quiver flag varieties. We
introduce \emph{equivariant quantum elementary polynomials} for these varieties and show that they give the relations.
When the equivariant parameters are set to zero, these polynomials are the coefficients of characteristic polynomials of specified matrices.
Our presentation specializes to those of Gasharov and Reiner for the cohomology ring of these Schubert varieties, and of Li, Song,
Xiong, and Yang for the quantum cohomology ring of the smooth Schubert divisors in the complete flag variety. We also define equivariant quantum Schubert polynomials for quiver Schubert varieties.
\end{abstract}

\maketitle

\section*{Introduction}

The partial flag variety $\Fl(n;\br)$ parametrizes successive quotients of $V:=\CC^n$ of dimensions
$r_1,\dots,r_\rho$, where $n=:r_0>r_1>\cdots>r_\rho>r_{\rho+1}:=0$. The small quantum cohomology ring of $\Fl(n;\br)$ has a Borel-type
presentation whose relations are given by \emph{quantum elementary polynomials} \cite{GiK,AS,Kim,CF}.

In this paper, we give such a presentation for the equivariant quantum cohomology rings of a family of smooth
Schubert varieties in $\Fl(n;\br)$, which we call \emph{quiver Schubert varieties}. The relations are
given by \emph{equivariant quantum elementary polynomials} for these varieties, which we define recursively.
We show that, when the equivariant parameters are set to zero,
they are the coefficients of the characteristic polynomials of specified matrices.

The partial flag variety $\Fl(n;\br)$ comes equipped with a tautological sequence of quotient bundles
$V_0:=V_{\Fl(n;\br)}\twoheadrightarrow V_1\twoheadrightarrow\cdots\twoheadrightarrow V_\rho$ of ranks $r_0,\dots,r_\rho$,
and a tautological sequence of subbundles $U_1\subset\cdots\subset U_\rho\subset V_0$ of ranks $n-r_1,\dots,n-r_\rho$, with
$V_i=V_0/U_i$.

Let $F_1\subset F_2\subset\dots\subset F_n=V$ be the standard flag, which we regard as a flag of trivial subbundles of $V_0$.
Let $\bk=(k_1,\dots,k_\rho)$ be a tuple of nonnegative integers. Set $k_0:=0$, $K_i:=\sum_{j\geq i}k_j$ and
$r'_i:=r_i-K_i$ for $0\leq i\leq\rho+1$, so that $r'_0=n-K_1$. If
\begin{equation}\label{eq:hypothesis-k}
r'_i>0\text{ and }k_i<r_{i-1}-r_{i+1}
\end{equation}
for $1\leq i\leq\rho$, we define the quiver Schubert variety $\Xk\subseteq\Fl(n;\br)$ to be the locus where
$U_i\subset F_{n-K_i}$ for $1\leq i\leq\rho$.
Since these inclusions are non-crossing in the sense of \cite{GR}, $\Xk$ is a smooth Schubert variety \cite{Ryan,Wolper}. 
Moreover, $\Xk$ is isomorphic to a quiver flag variety \cite{Craw},
with tautological bundles $W_i=F_{n-K_i}/U_i\subset V_i$ of ranks $r'_i$ (Section~\ref{sec:quiver}), and we write
$\br':=(r'_1,\dots,r'_\rho)$. We also write $W_0$ for the trivial bundle $F_{n-K_1}$ of rank $r'_0$.
 By condition \eqref{eq:hypothesis-k}, $\Xk$ is Fano (Section~\ref{sec:proof-A}). Under the isomorphism of Remark~\ref{rem:duality}, 
 $\Xk$ corresponds to a Schubert variety in $\Fl(n;n-r_\rho,\dots,n-r_1)$ defined by inclusions of the form $F_m\subset U_j$.

Let $\ZZ[q][\sigma]$ be the polynomial ring in independent variables
\[
\sigma^l_1,\dots,\sigma^l_{r_l-r_{l+1}}
\]
for $0\leq l\leq\rho$ and quantum parameters $q_1,\dots,q_\rho$, where $\deg\sigma^l_m=m$ and
$\deg q_i=\delta_i:=r_{i-1}-r_{i+1}-k_i$. Note that $\delta_i$ is positive by condition \eqref{eq:hypothesis-k}. By
convention, we set $\sigma^l_0:=1$ and $\sigma^l_m:=0$ when $m<0$ or $m>r_l-r_{l+1}$.

Let $T\cong(\CC^*)^n$ be the torus of diagonal matrices in $GL(V)$, and let $\Lambda:=\HH^*_T(\mathrm{pt})$. The standard basis
$\et_1,\dots,\et_n$ of the character group of $T$, defined by $\et_j(z)=z_j$, identifies
$\Lambda$ with the polynomial ring $\ZZ[\et]:=\ZZ[\et_1,\dots,\et_n]$, where $\deg\et_j=1$. The torus $T$ acts on
$\Fl(n;\br)$ via its action on $V$. Since the subspaces $F_j$ are $T$-invariant, so is $\Xk$, and the bundles $V_i$ and $W_i$ on $\Xk$ are $T$-equivariant.
The equivariant quantum cohomology ring $\QH^*_T(\Xk)$ is a deformation of $\HH^*_T(\Xk)$ by the quantum parameters
$q_1,\dots,q_\rho$. When $\et$ is set to zero, we obtain the quantum cohomology ring $\QH^*(\Xk)$.

For $\Fl(n;\br)$, the equivariant quantum cohomology ring has a presentation with relations $e^q_a(n)=e_a(\et_1,\dots,\et_n)$,
where the $e^q_a(n)$ are quantum elementary polynomials \cite{KimEq,AC}. For $\Xk$,
we define the homogeneous polynomials $e^{q,\bk}_a(r_l,\et)\in\Lambda[q][\sigma]$ of degree $a$ recursively as follows. Let
$e^{q,\bk}_a(r_\rho,\et):=\sigma^{\rho}_a$, $e^{q,\bk}_0(r_{\rho+1},\et):=1$ and $e^{q,\bk}_a(r_{\rho+1},\et):=0$ for
$a>0$, and let
\begin{equation}\label{eq:recursion-T}
e^{q,\bk}_a(r_{l-1},\et)
=\sum_{m=0}^{r_{l-1}-r_l}\sigma^{l-1}_me^{q,\bk}_{a-m}(r_l,\et)
\;+\;\cq_l\sum_{b=0}^{k_l}e_b(\et_{n-K_l+1},\dots,\et_{n-K_{l+1}})e^{q,\bk}_{a-\delta_l-b}(r_{l+1},\et),
\end{equation}
for $1\leq l\leq\rho$ and $a\geq0$, where $\et_{n-K_l+1},\dots,\et_{n-K_{l+1}}$ are the weights of
$F_{n-K_{l+1}}/F_{n-K_l}$, which has dimension $k_l$, and we set $e^{q,\bk}_b(r_j,\et):=0$ when $b<0$. Here,
$\cq_l:=(-1)^{r_{l-1}-r_l+1}q_l$ in order to simplify signs. We write $e^q_a(r_l,\et)$ when $\bk$ is understood.
We call these the \emph{equivariant quantum elementary polynomials} for $\Xk$, and $e^q_a(r_l):=e^q_a(r_l,0)$ the \emph{quantum elementary polynomials} for $\Xk$. The $e^q_a(r_l)$ satisfy
\begin{equation}\label{eq:modified-quantum-recursion}
e^q_a(r_{l-1})
=\sum_{m=0}^{r_{l-1}-r_l}\sigma^{l-1}_me^q_{a-m}(r_l)
\;+\;\cq_le^q_{a-\delta_l}(r_{l+1}).
\end{equation}
Note that $e^q_0(r_l,\et)=1$ and $e^q_a(r_l,\et)=0$ for $a>r_l$, by the recursion \eqref{eq:recursion-T}.
We also define homogeneous polynomials $\tilde{e}^q_a(r_l,\et)\in\Lambda[q][\sigma]$ of degree $a$ by
\begin{equation}\label{eq:e-tilde-T}
\sum_{a\geq0}e^q_a(r_l,\et)=\left(\sum_{a\geq0}\tilde{e}^q_a(r_l,\et)\right)\prod_{m=n-K_l+1}^{n}(1+\et_m)
\end{equation}
for $0\leq l\leq\rho$.
We use an equivariant version of a theorem of Gu and Kalashnikov \cite{GK} on the quantum cohomology of Fano quiver flag
varieties to obtain the following Borel-type presentation of $\QH^*_T(\Xk)$:

\begin{thm}\label{thm:A}
There is an isomorphism of graded $\Lambda[q]$-algebras
\[
\QH^*_T(\Xk)\;\cong\;\Lambda[q][\sigma]/I^{q,\bk}_T,
\]
where $I^{q,\bk}_T$ is the ideal
\[
\left\langle e^{q,\bk}_a(n,\et)-e_a(\et_1,\dots,\et_n),\ \tilde{e}^{q,\bk}_b(r_l,\et):
1\leq a\leq n-K_1,\ 1\leq l\leq\rho,\ r'_l<b\leq r'_l+k_l\right\rangle.
\]
When $\et$ is set to zero, we obtain an isomorphism of graded $\ZZ[q]$-algebras
\[
\QH^*(\Xk)\;\cong\;\ZZ[q][\sigma]\big/\left\langle e^{q,\bk}_a(n),\ e^{q,\bk}_b(r_l):1\leq a\leq n-K_1,\ 1\leq l\leq\rho,\ r'_l<b\leq r'_l+k_l\right\rangle.
\]
Moreover, under these isomorphisms, for $0\leq l\leq\rho$, $e^{q,\bk}_a(r_l,\et)$ corresponds to $c^T_a(V_l)$,
$\tilde{e}^{q,\bk}_a(r_l,\et)$ to $c^T_a(W_l)$, and $e^{q,\bk}_a(r_l)$ to $c_a(V_l)$.
\end{thm}

On $\Xk$, for $0\leq l\leq\rho$, the quotient $V_l/W_l$ is the trivial bundle $V/F_{n-K_l}$, with weights $\et_{n-K_l+1},\dots,\et_n$, so that
\begin{equation}\label{eq:cV}
c^T(V_l)=c^T(W_l)\prod_{m=n-K_l+1}^{n}(1+\et_m),
\end{equation}
and \eqref{eq:e-tilde-T} is the corresponding identity in $\Lambda[q][\sigma]$.
In terms of Chern classes, the relations are $c^T_a(V_0)=e_a(\et_1,\dots,\et_n)$ for $1\leq a\leq n-K_1$, since $V_0$ is
trivial, and $c^T_b(W_l)=0$ for $1\leq l\leq\rho$ and $r'_l<b\leq r'_l+k_l$, since $W_l$ has rank $r'_l$.

We write $I^{q,\bk}$ for the ideal in the presentation of $\QH^*(\Xk)$ given by Theorem~\ref{thm:A}. When $q$ is set to zero, we obtain a presentation of
$\HH^*_T(\Xk)$ that extends the Gasharov--Reiner presentation of $\HH^*(\Xk)$ \cite{GR}.
When $\bk=\mathbf{0}$, the $e^{q,\mathbf{0}}_a(r_l)$ are the quantum elementary polynomials for
$\Fl(n;\br)$ \cite{CF}, and we recover the presentations of \cite{GiK,AS,Kim,CF,KimEq}. When
$\Fl(n;\br)$ is the complete flag variety and $\bk=(1,0,\dots,0)$, $\Xk$ is a smooth Schubert divisor, and we recover the
presentation of Li, Song, Xiong, and Yang \cite{LSXY} (Examples~\ref{ex:lsxy-T} and~\ref{ex:lsxy-column}).

For $\Fl(n;\br)$, the quantum elementary polynomials are the coefficients of the characteristic
polynomial of a specified matrix \cite{GiK,AS,Kim,CF}. To state the corresponding result for $\Xk$,
for $0\leq l\leq\rho+1$ let $E_l(\pt)$ be the monic polynomial of degree $r_l$ given by
\begin{equation}\label{eq:E-def}
E_l(\pt):=\sum_{a\geq0}e^q_a(r_l)\pt^{r_l-a}.
\end{equation}
In particular, $E_{\rho+1}=1$.
For $0\leq l\leq\rho$ let $\widetilde{\Sigma}_l(\pt)$ be the polynomial part of $E_l/E_{l+1}$, and write its coefficients as
\[
\widetilde{\Sigma}_l(\pt)=\sum_{v=0}^{r_l-r_{l+1}}\tilde{\sigma}^{l}_v\pt^{r_l-r_{l+1}-v}.
\]

Let $M^{\mathrm{sub}}$ be the $n\times n$ matrix with $-1$ in each position $(j+1,j)$ and zeros
elsewhere. Let $M^{\tilde{\sigma}}=\operatorname{diag}(\widetilde{D}^{\rho},\widetilde{D}^{\rho-1},\dots,\widetilde{D}^{0})$
be the block-diagonal $n\times n$ matrix with $(r_l-r_{l+1})\times(r_l-r_{l+1})$ blocks
\[
\widetilde{D}^l =
\begin{pmatrix}
0 & \cdots & 0 & \tilde{\sigma}^l_{r_l-r_{l+1}} \\
\vdots & & \vdots & \vdots \\
0 & \cdots & 0 & \tilde{\sigma}^l_1
\end{pmatrix}.
\]
For $0\leq l\leq\rho$ let $I_l:=\{r_{l+1}+1,\dots,r_l\}$, so that
 $\widetilde{D}^l$ is the submatrix of $M^{\tilde{\sigma}}$ in rows and columns $I_l$.
Let $M^{q,\bk}$ be the $n\times n$ matrix defined in \eqref{eq:column}, whose entries, like the $\tilde{\sigma}^l_v$, are obtained
from the $\sigma^l_m$ and the $q_i$ by division (Section~\ref{sec:matrix}). Set
\[
\widetilde{M}:=M^{\mathrm{sub}}+M^{\tilde{\sigma}}+M^{q,\bk},
\]
and for $0\leq l\leq\rho$ write $\widetilde{M}_l$ for its top-left $r_l\times r_l$ submatrix. We prove the following.

\begin{thm}\label{thm:B}
For $0\leq l\leq\rho$, in $\ZZ[q][\sigma][\pt]$,
\[
\det\left(\widetilde{M}_l+\pt\Id\right)=E_l.
\]
That is, the coefficients of $\det\left(\widetilde{M}_l+\pt\Id\right)$ are the quantum elementary polynomials
$e^q_a(r_l)$ for $\Xk$.
\end{thm}

When $\bk=\mathbf{0}$, we recover the matrix of \cite[(3)]{AC} (Section~\ref{sec:entries}).
For $\Fl(7;5,4,2)$ with $\bk=(2,2,0)$, the matrix $\widetilde{M}$ is displayed in Example~\ref{ex:7542-matrix}.

For a smooth Fano Schubert variety $X$ in a flag variety $G/P$, Li, Rietsch, and Yang conjecture that
$\QH^*(X)\otimes\CC$ with the quantum parameters inverted is isomorphic to the Jacobi ring of a Lie-theoretic
superpotential that they construct for Schubert varieties \cite[Conjecture~1.4]{LRY}. They prove the conjecture for the
divisor of Example~\ref{ex:lsxy-T} \cite[Theorem~1.6]{LRY} using the presentation of \cite{LSXY},
whose relations are coefficients of characteristic polynomials. We will discuss the application of Theorem~\ref{thm:B} to their conjecture for quiver Schubert varieties in future work.

In Section~\ref{sec:quiver} we describe $\Xk$ as a quiver flag variety and as a
Schubert variety, and in Sections~\ref{sec:proof-A} and~\ref{sec:matrix} we prove Theorems~\ref{thm:A} and~\ref{thm:B}.
In Section~\ref{sec:entries} we give a closed formula for the columns of $\widetilde{M}$ when $\br'$ is weakly decreasing.
In Section~\ref{sec:schubert-poly} we define equivariant quantum Schubert
polynomials for $\Xk$ and obtain a $\Lambda[q]$-basis of $\QH^*_T(\Xk)$ consisting of such polynomials.

\section*{Use of AI tools} AI (Claude Opus and Claude Fable) was used for computations and checks of examples, for literature and citation searches, to identify gaps and inconsistencies, and to edit drafts. It suggested the statement of Lemma 3.1 as a tool for the proof of Theorem B.

\section{Quiver Schubert varieties}
\label{sec:quiver}

Quiver flag varieties were introduced by Craw \cite{Craw}; they are smooth projective quiver moduli spaces that
generalize flag varieties. A quiver flag variety $Y$ is determined by a finite acyclic quiver with a unique source and a
dimension vector, which is $1$ at the source; we write $1,\dots,\rho$ for its other vertices and
$r'_1,\dots,r'_\rho$ for their dimensions.
There are tautological bundles $W_1,\dots,W_\rho$ on $Y$ of ranks $r'_1,\dots,r'_\rho$. Each $W_i$ is globally
generated, and the paths from the source to vertex $i$ give a basis of $\HH^0(Y,W_i)$ \cite[Corollary~3.5]{Craw}.

For a quiver flag variety $Y$ and an arrow $a$ with tail $s(a)$ and
head $t(a)$, composition of paths with $a$ is an inclusion $\HH^0(Y,W_{s(a)})\to \HH^0(Y,W_{t(a)})$.
For a vector space $V'$, we write $\Gr(V',r)$ for the Grassmannian of quotients of $V'$ of dimension $r$.
The construction of flag varieties as subvarieties of products of Grassmannians generalizes to
quiver flag varieties:

\begin{proposition}[{\cite[Proposition~3.1]{Kal}}]\label{prop:zl}
Let $Y$ be a quiver flag variety with $\rho>1$. Then $Y$ is cut out of $\prod_{i=1}^\rho\Gr(\HH^0(Y,W_i),r'_i)$ by the
tautological section of
\[
\bigoplus_a\mathcal{S}_{s(a)}^*\otimes\mathcal{Q}_{t(a)},
\]
the sum over the arrows $a$ that do not start at the source,
where $\mathcal{S}_i$ and $\mathcal{Q}_i$ are the pullbacks of the tautological subbundle and quotient bundle on the $i$-th
factor.
\end{proposition}

By the proof of \cite[Proposition~3.1]{Kal}, the component of this section for an arrow $a$ is induced by the inclusion
$\HH^0(Y,W_{s(a)})\to \HH^0(Y,W_{t(a)})$, and $W_i$ is the restriction of $\mathcal{Q}_i$ as a quotient of $\HH^0(Y,W_i)\otimes\mathcal{O}$.

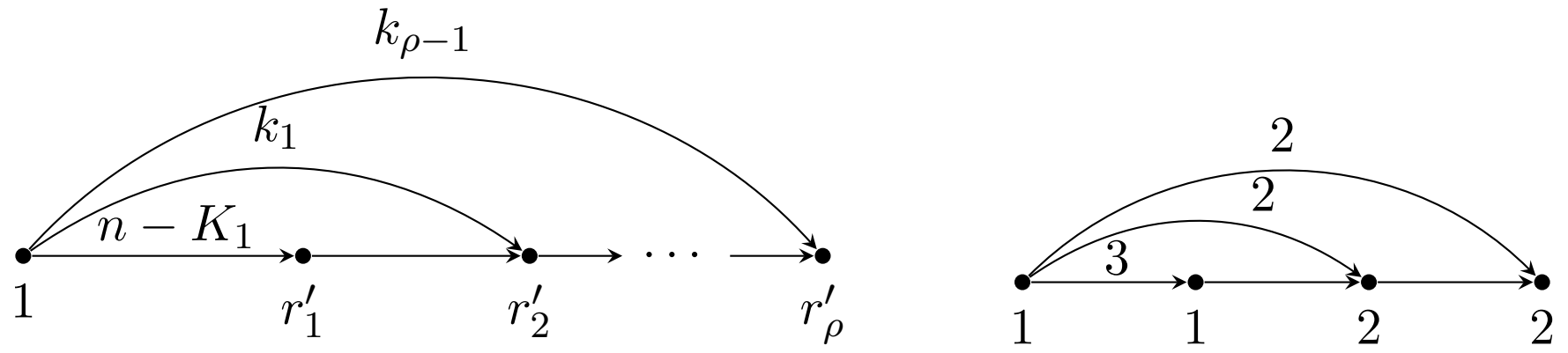
\begin{figure}[h]
\centering
\begin{tikzpicture}[>=stealth,every node/.style={font=\small},dot/.style={circle,fill,inner sep=1.2pt}]
\node[dot,label=below:{$1$}] (s) at (0,0) {};
\node[dot,label=below:{$r'_1$}] (v1) at (2.1,0) {};
\node[dot,label=below:{$r'_2$}] (v2) at (3.8,0) {};
\node (d) at (4.9,0) {$\cdots$};
\node[dot,label=below:{$r'_\rho$}] (v4) at (6.0,0) {};
\draw[->] (s) -- node[above,pos=0.55,inner sep=1.5pt]{$n-K_1$} (v1);
\draw[->] (v1) -- (v2);
\draw[->] (v2) -- (d);
\draw[->] (d) -- (v4);
\draw[->] (s) to[bend left=35] node[above]{$k_1$} (v2);
\draw[->] (s) to[bend left=48] node[above]{$k_{\rho-1}$} (v4);
\end{tikzpicture}
\qquad
\begin{tikzpicture}[>=stealth,every node/.style={font=\small},dot/.style={circle,fill,inner sep=1.2pt}]
\node[dot,label=below:{$1$}] (s) at (0,0) {};
\node[dot,label=below:{$1$}] (v1) at (1.3,0) {};
\node[dot,label=below:{$2$}] (v2) at (2.6,0) {};
\node[dot,label=below:{$2$}] (v3) at (3.9,0) {};
\draw[->] (s) -- node[above,pos=0.55,inner sep=1.5pt]{$3$} (v1);
\draw[->] (v1) -- (v2);
\draw[->] (v2) -- (v3);
\draw[->] (s) to[bend left=35] node[above,pos=0.7]{$2$} (v2);
\draw[->] (s) to[bend left=45] node[above]{$2$} (v3);
\end{tikzpicture}
\caption{Left, the quiver of $\Xk$, vertices labeled by dimension and arrows by multiplicity;
right, the quiver of Example~\ref{ex:run}, $\Fl(7;5,4,2)$ with $\bk=(2,2,0)$.}
\label{fig:quiver}
\end{figure}

The quiver of $\Xk$, shown in Figure~\ref{fig:quiver}, has vertices
$1,\dots,\rho$ and one arrow between consecutive vertices, with $n-K_1$ arrows from
the source to vertex $1$ and $k_{i-1}$ arrows from the source to vertex $i\geq2$.
Let $e_1,\dots,e_n$ be the standard basis of $V$, with $F_m=\langle e_1,\dots,e_m\rangle$.
We label the arrows from the source
to vertex $1$ by $e_1,\dots,e_{n-K_1}$, and those to vertex $i\geq2$ by the $e_m$ with
$n-K_{i-1}<m\leq n-K_i$.

For the quiver flag variety $Y$ of the quiver in Figure~\ref{fig:quiver}, we identify $\HH^0(Y,W_i)$ with $F_{n-K_i}$ by sending each path from
the source to the label of its first arrow. Under this identification, composition with the arrow from vertex $i$ to
vertex $i+1$ is the inclusion $F_{n-K_i}\subset F_{n-K_{i+1}}$.

With this identification, we have the following.
\begin{theorem}\label{thm:quiver-flag}
The quiver Schubert variety $\Xk$ is isomorphic to the quiver flag variety $Y$ of the quiver in Figure~\ref{fig:quiver},
under an isomorphism that identifies $\HH^0(Y,W_i)$ with $F_{n-K_i}$ as above and $W_i$ with $F_{n-K_i}/U_i$.
\end{theorem}

\begin{proof}
For $\rho=1$, both varieties are $\Gr(F_{n-K_1},r'_1)$, so let $\rho>1$.
By Proposition~\ref{prop:zl}, writing $U_i$ for the fiber of $\mathcal{S}_i$, the quiver flag
variety is the locus in $\prod_{i=1}^{\rho}\Gr(F_{n-K_i},r'_i)$ where the section of
$\bigoplus_{i=1}^{\rho-1}\mathcal{S}_i^*\otimes\mathcal{Q}_{i+1}$ given by the inclusions $F_{n-K_i}\subset F_{n-K_{i+1}}$
vanishes, that is, where $U_i\subset U_{i+1}$ for $1\leq i<\rho$. Since $\Gr(F_{n-K_i},r'_i)$ is the locus in
$\Gr(V,r_i)$ where $U_i\subset F_{n-K_i}$, the quiver flag variety is $\Xk$, and $W_i$, the restriction of $\mathcal{Q}_i$, is $F_{n-K_i}/U_i$.
\end{proof}

By Theorem~\ref{thm:quiver-flag} and \cite[\S2(d)]{Kal}, $\Xk$ is irreducible of dimension
\[
\dim \Xk=\sum_{i=1}^{\rho}r'_i(r'_{i-1}+k_{i-1}-r'_i)=\sum_{i=1}^{\rho}(r_{i-1}-r_i)r'_i.
\]

We write a point of $\Fl(n;\br)$ as a flag $U_1\subset\cdots\subset U_\rho\subset V$, with $\dim U_i=n-r_i$, using the same
letters as for the tautological subbundles. The Schubert varieties in $\Fl(n;\br)$ are indexed by the set $S^{\br}$ of permutations $u\in S_n$ with $u(j)<u(j+1)$ for
$j\notin\{r_1,\dots,r_\rho\}$. We write $u\in S^{\br}$ in one-line notation $[u(1)\cdots u(n)]$. For $u\in S^{\br}$, the Schubert variety
$\Omega_u\subseteq\Fl(n;\br)$ is the locus where
\[
\dim(U_l\cap F_m)\geq\#\{j>r_l:\ u(j)\leq m\}
\]
for $1\leq m\leq n$ and $1\leq l\leq\rho$. It has codimension $\ell(u)$, the length of $u$.

To identify $\Xk$, we define a permutation $w_{\bk}\in S^{\br}$.
For $1\leq i\leq\rho$, we let $w_{\bk}(r_i+1)<\dots<w_{\bk}(r_{i-1})$ be the $r_{i-1}-r_i$ largest elements of
$\{1,\dots,n-K_i\}$ not among $w_{\bk}(r_{i-1}+1),\dots,w_{\bk}(n)$, and we let $w_{\bk}(1)<\dots<w_{\bk}(r_\rho)$ be the
remaining values.

\begin{proposition}\label{prop:schubert}
The quiver Schubert variety $\Xk$ is the Schubert variety $\Omega_{w_{\bk}}\subseteq\Fl(n;\br)$.
\end{proposition}

\begin{proof}
Write $w=w_{\bk}$. The values of $w$ in positions greater than $r_i$ are at most $n-K_i$, so the condition defining
$\Omega_w$ for $m=n-K_i$ and $l=i$ is $\dim(U_i\cap F_{n-K_i})\geq n-r_i$, that is, $U_i\subset F_{n-K_i}$. Therefore
$\Omega_w\subseteq\Xk$. 
Each value of $w$ in positions $r_i+1,\dots,r_{i-1}$ has exactly 
$K_i$ larger values to its left, namely those greater than
$n-K_i$, so $\ell(w)=\sum_i(r_{i-1}-r_i)K_i=\dim\Fl(n;\br)-\dim\Xk$. Since $\Xk$ is irreducible, $\Omega_w=\Xk$.
\end{proof}

\begin{example}\label{ex:run}
For $\Fl(7;5,4,2)$ with $\bk=(2,2,0)$ we have $\br'=(1,2,2)$. Here $\Xk$ is the Schubert variety
corresponding to the permutation $w_{\bk}=[14|67|5|23]$, defined by $U_1\subset F_3$ and $U_2\subset F_5$,
where $\dim U_1=2$ and $\dim U_2=3$.
\end{example}

\begin{remark}\label{rem:duality}
Under the isomorphism of $\Fl(n;\br)$ with $\Fl(n;n-r_\rho,\dots,n-r_1)$ sending $U_i$ to $(V/U_i)^*\subset V^*$ and $F_{n-m}$ to $(V/F_{n-m})^*$, the Schubert
variety $\Omega_u$ corresponds to the Schubert variety $\Omega'_{u'}$ of $\Fl(n;n-r_\rho,\dots,n-r_1)$, where $u'(j)=n+1-u(n+1-j)$.
With $\et_j$, $V_l$ and $W_l$ replaced by $-\et_{n+1-j}$, $U_{\rho+1-l}^*$ and $(U_{\rho+1-l}/F_{K_l})^*$, Theorem~\ref{thm:A} also holds for the Schubert varieties
$\Omega'_{w_{\bk}'}$, which are defined by inclusions of the form $F_m\subset U_j$.
\end{remark}

\section{Quantum cohomology and the proof of Theorem~\ref{thm:A}}
\label{sec:proof-A}
In this section we prove Theorem~\ref{thm:gk-T}, an equivariant version for $\Xk$ of part of \cite[Theorem~3.1]{GK}, and use it to prove Theorem~\ref{thm:A}.

\subsection{Quantum cohomology of Fano quiver flag varieties}\label{sec:qh-quiver}

Let $Y$ be a quiver flag variety as in Section~\ref{sec:quiver}.
By \cite[(2.1)]{Kal}, the exponent of $\det W_i$ in the anticanonical bundle of $Y$ is
\[
\sum_{t(a)=i}r'_{s(a)}\;-\sum_{s(a)=i}r'_{t(a)},
\]
where $r'_{s(a)}:=1$ when $s(a)$ is the source. If these exponents
are positive, then $Y$ is Fano \cite[\S2(d)]{Kal}.

If $Y$ is Fano, its quantum cohomology ring $\QH^*(Y)$ is a commutative and associative graded algebra over
$\ZZ[q]:=\ZZ[q_1,\dots,q_\rho]$ \cite[Theorem~7.1.1 and \S7.5]{MS}, \cite[Theorem~1.1]{LT}, where $q_i$ is a quantum parameter whose degree is the exponent of $\det W_i$ above. As a
module, $\QH^*(Y)$ is $\ZZ[q]\otimes_{\ZZ}\HH^*(Y)$, where $\HH^*(Y):=\HH^*(Y,\ZZ)$ is free since $Y$ is a tower of
Grassmann bundles \cite{Craw}, and we identify $\alpha\in \HH^*(Y)$ with $1\otimes\alpha$.
For $\alpha,\beta\in \HH^*(Y)$, the quantum product $\alpha*\beta$ in $\QH^*(Y)$ is defined by
\[
\int_Y(\alpha*\beta)\cdot\gamma=\sum_{\dd}\bq^{\dd}\int_{[\overline{M}_{0,3}(Y,\dd)]^{\mathrm{vir}}}
\mathrm{ev}_1^*\alpha\cdot\mathrm{ev}_2^*\beta\cdot\mathrm{ev}_3^*\gamma
\]
for $\gamma\in\HH^*(Y)$, where $\dd=(d_1,\dots,d_\rho)$ ranges over $\rho$-tuples of nonnegative integers,
$\bq^{\dd}:=q_1^{d_1}\cdots q_\rho^{d_\rho}$,
and $\overline{M}_{0,3}(Y,\dd)$ is the Kontsevich moduli space of three-pointed genus-zero stable maps $f\colon C\to Y$ such that
$\int_Cf^*c_1(W_i)=d_i$ for all $i$, with evaluation morphisms $\mathrm{ev}_1,\mathrm{ev}_2,\mathrm{ev}_3$ (see \cite{FP,GP}).

By Theorem~\ref{thm:quiver-flag}, the exponent of $\det W_i$ in the anticanonical bundle of $\Xk$ is
$(r'_{i-1}+k_{i-1})-r'_{i+1}=\delta_i$, which is positive by condition \eqref{eq:hypothesis-k}, so $\Xk$ is Fano and $q_i$
has degree $\delta_i$.

The Schubert cells of $\Fl(n;\br)$ are $T$-invariant, and $\Xk$ is a union of Schubert cells, so $\HH^*_T(\Xk)$ is a
free $\Lambda$-module \cite{AC}. The equivariant quantum cohomology ring $\QH^*_T(\Xk)$ is a commutative and associative
graded algebra over $\Lambda[q]$ \cite[\S2.1]{CFKS} (see Remark~\ref{rem:integral} for integrality). As a module,
$\QH^*_T(\Xk)$ is $\Lambda[q]\otimes_\Lambda \HH^*_T(\Xk)$, so it is free over $\Lambda[q]$, and we identify
$\alpha\in \HH^*_T(\Xk)$ with $1\otimes\alpha$.

For $\alpha,\beta\in \HH^*_T(\Xk)$, the quantum product $\alpha*\beta$ in $\QH^*_T(\Xk)$ is defined by
\begin{equation}\label{eq:qh-T}
\pi^T_*\left((\alpha*\beta)\cdot\gamma\right)=\sum_{\dd}\bq^{\dd}
\pi^T_*\left(\mathrm{ev}_1^*\alpha\cdot\mathrm{ev}_2^*\beta\cdot\mathrm{ev}_3^*\gamma\right)
\end{equation}
for $\gamma\in\HH^*_T(\Xk)$, where $\pi^T_*$ is the equivariant pushforward to a point, from $\Xk$ on the left side and from
$\overline{M}_{0,3}(\Xk,\dd)$ with its $T$-equivariant virtual class \cite{GP} on the right side. When $\bk=\mathbf{0}$, $\QH^*_T(\Xk)$ is the ring $\QH^*_T(\Fl(n;\br))$ of \cite{AC}.

\begin{remark}\label{rem:integral}
Although the virtual class has rational coefficients, the right side of \eqref{eq:qh-T} lies in $\Lambda[q]$.
Indeed, for $N\geq n$, its coefficient of each monomial of degree less than $N$ in each $\et_m$ is a
Gromov--Witten invariant, for a curve class in a fiber, of an $\Xk$-bundle over $(\mathbb{P}^{N-1})^n$ (see \cite[\S1]{GP},
\cite[Proposition~3]{KKP}). This bundle is the quiver flag variety \cite{Craw} of the quiver obtained from
Figure~\ref{fig:quiver} by inserting, on each arrow from the source, a vertex of dimension $1$ with $N$ arrows
from the source, and adding $k_\rho$ more such vertices. Since $N>r'_i$ for all $i$, it is Fano \cite[\S2(d)]{Kal}, so these invariants are integers \cite[Theorem~7.1.1 and \S7.5]{MS}, \cite[Theorem~1.1]{LT}.
\end{remark}

\subsection{The abelian/nonabelian correspondence}

Let $T_Q$ be the torus of \cite[Definition~4.7]{GK}, which has one factor $\CC^*$ for each arrow of the quiver of $\Xk$
and acts on $\Xk$ and on its abelianization \cite[\S2]{GK}.
The factors of $T$ with index $m>n-k_\rho$ act trivially on
$\Xk$, since $U_\rho\subset F_{n-k_\rho}$. By the identification of $\HH^0(\Xk,W_i)$ with $F_{n-K_i}$ in Section~\ref{sec:quiver}, $T$ acts with weight $\et_m$ on the
section given by a path whose first arrow is labeled $e_m$. It follows that $T$ acts on $\Xk$ through the homomorphism $T\to T_Q$ that is $\et_m$ on the
arrow labeled $e_m$ and trivial on the arrows from vertex $i$ to vertex $i+1$.

Since the divisor associated to the arrow
labeled $e_m$ is the zero locus of a section of weight $\et_m$, the equivariant parameter of
this arrow in \cite[\S4.2]{GK} is $-\et_m$, and that of each arrow from vertex $i$ to vertex $i+1$ is $0$ (see Example~\ref{ex:p1}).

Let $x_i=(x_{i1},\dots,x_{ir'_i})$ be variables for $1\leq i\leq\rho$, and write $x=(x_1,\dots,x_\rho)$. Let
$W:=\prod_iS_{r'_i}$ be the product of symmetric groups, where $S_{r'_i}$ permutes the variables $x_i$, and write
$\omega:=\prod_i\prod_{j<j'}(x_{ij}-x_{ij'})$. Set $x_{0p}:=\et_p$ for $1\leq p\leq n-K_1$.
Let $J^{\mathrm{ab}}_{q,T}$ be the ideal of $\Lambda[x,q]$
generated by the relations of \cite[\S4.1]{GK} with these equivariant parameters,
\begin{equation}\label{eq:gk-generator-T}
\prod_{m=n-K_{i-1}+1}^{n-K_i}(x_{ij}-\et_m)\prod_{p=1}^{r'_{i-1}}(x_{ij}-x_{i-1,p})
\;-\;(-1)^{r'_i-1}q_i\prod_{p=1}^{r'_{i+1}}(x_{i+1,p}-x_{ij}),
\end{equation}
for $1\leq i\leq\rho$ and $1\leq j\leq r'_i$. Let $J_{q,T}$ be the homogeneous ideal of $\Lambda[x,q]^{W}$ given by
\[
J_{q,T}:=\left\{f\in\Lambda[x,q]^{W}: f\omega\in J^{\mathrm{ab}}_{q,T}\right\}.
\]
When $\et$ is set to zero, the generator \eqref{eq:gk-generator-T} becomes the relation of
\cite[\S4.1]{GK} for $x_{ij}$; let $J^{\mathrm{ab}}_q$ be the ideal of $\CC[x,q]$ generated by these relations.
For $\Xk$, by \cite[Theorem~3.1]{GK}, we have an isomorphism
\begin{equation}\label{eq:gk}
\QH^*(\Xk)\otimes\CC\;\cong\;\CC[x,q]^{W}\big/\{f: f\omega\in J^{\mathrm{ab}}_q\},
\end{equation}
where, by the proof of \cite[Proposition~4.6]{GK}, the isomorphism sends the elementary symmetric polynomials
$e_a(x_i)$ to the Chern classes $c_a(W_i)$. In particular, the homomorphism
$\CC[x,q]^{W}\to\QH^*(\Xk)\otimes\CC$ vanishes on $\{f: f\omega\in J^{\mathrm{ab}}_q\}$. We use the following
$T$-equivariant version of this statement.

\begin{theorem}\label{thm:gk-T}
The homomorphism of $\Lambda[q]$-algebras $\Lambda[x,q]^{W}\to\QH^*_T(\Xk)$ that sends $e_a(x_i)$ to
$c^T_a(W_i)$ for $1\leq i\leq\rho$ and $1\leq a\leq r'_i$ vanishes on $J_{q,T}$.
\end{theorem}

\begin{proof}
The argument is that of \cite[Theorem~3.1]{GK} with the torus $T$, and we indicate the changes; we take the $I$-functions and
$J$-functions of \cite[\S4.2]{GK} with the equivariant parameters above. We work in
$\QH^*_T(\Xk)\otimes\CC$. By \cite[Corollary~4.18]{GK} (see \cite[Corollary~7.3.2]{CFK}) and \cite[Corollary~6.1.1]{Webb},
the $T$-equivariant $J$-functions of $\Xk$ and of its abelianization satisfy the abelian/nonabelian correspondence.

In the proof of \cite[Corollary~4.13]{GK}, the hypothesis of
\cite[Theorem~4.3.6]{CFKS} that the Fano index is at least two is used only to show that a change of coordinates is trivial.
This holds for every $\Xk$ by the degree count of \cite[Lemma~4.2]{GK}, since the generator \eqref{eq:gk-generator-T}
has degree $r'_{i-1}+k_{i-1}$ in $x_{ij}$, as in \cite[(6)]{GK}.

Since $\Xk$ is a $T$-invariant subvariety of $\Fl(n;\br)$, its $T$-equivariant cohomology is generated by divisors
after localization, by the argument of \cite[\S4.1]{CFKS} for $\Fl(n;\br)$ using \cite[Lemma~4.1.3]{CFKS}.
By \cite[Theorem~4.3.6]{CFKS}, which applies to $\Xk$ by \cite[Lemmas~6.4.2 and~6.4.3]{Webb},
we obtain the $T$-equivariant version of \cite[Conjecture~4.1]{GK} for $\Xk$.

By \cite[Corollary~0.3]{Giv}, the generators \eqref{eq:gk-generator-T} are relations in the $T$-equivariant quantum
cohomology ring of the abelianization, and the statement follows over $\CC$ as in \cite[Lemma~4.5 and Proposition~4.6]{GK},
using the equivariant form of Martin's integration formula \cite[(3.1.3)]{CFKS}. It follows over $\ZZ$, since
$\QH^*_T(\Xk)$ is free as an abelian group.
\end{proof}

\subsection{The presentation}\label{sec:presentation}

We define a homomorphism $\psi$ from $\Lambda[q][\sigma]$ to $\Lambda[x,q]^{W}/J_{q,T}$ that vanishes on $I^{q,\bk}_T$.

For $0\leq l\leq\rho+1$ let
\[
E_l(\pt,\et):=\sum_{a\geq0}e^q_a(r_l,\et)\pt^{r_l-a},
\]
so that $E_l(\pt,0)$ is the polynomial $E_l$ of \eqref{eq:E-def}, and for $0\leq l\leq\rho$ let
\[
\Sigma_l(\pt):=\sum_{m=0}^{r_l-r_{l+1}}\sigma^l_m\pt^{r_l-r_{l+1}-m}.
\]
For $1\leq l\leq\rho$, the recursion
\eqref{eq:recursion-T} is the identity
\begin{equation}\label{eq:E-recursion-T}
E_{l-1}(\pt,\et)=\Sigma_{l-1}(\pt)E_l(\pt,\et)
+\cq_l\prod_{m=n-K_l+1}^{n-K_{l+1}}(\pt+\et_m)E_{l+1}(\pt,\et)
\end{equation}
in $\Lambda[q][\sigma][\pt]$.
For $0\leq i\leq\rho$ write
\[
\widetilde{X}_i(\pt):=\prod_{p=1}^{r'_i}(\pt+x_{ip})\text{ and }X_i(\pt):=\widetilde{X}_i(\pt)\prod_{m=n-K_i+1}^{n}(\pt+\et_m),
\]
and set $\widetilde{X}_{\rho+1}=X_{\rho+1}:=1$.
\begin{lemma}\label{lem:psi-chern}
There is a homomorphism $\psi\colon\Lambda[q][\sigma]\to\Lambda[x,q]^{W}/J_{q,T}$ of graded
$\Lambda[q]$-algebras such that
\[
\psi\left(e^q_a(r_l,\et)\right)=e_a(x_{l1},\dots,x_{lr'_l},\et_{n-K_l+1},\dots,\et_n)
\]
for $0\leq l\leq\rho$ and $0\leq a\leq r_l$. Equivalently, $\psi(E_l(\pt,\et))=X_l$. Moreover, $\psi\left(\tilde{e}^q_a(r_l,\et)\right)=e_a(x_{l1},\dots,x_{lr'_l})$ for $a\geq0$.
\end{lemma}

\begin{proof}
For $1\leq l\leq\rho$, dividing by the monic polynomial $\widetilde{X}_l(\pt)$ in $\Lambda[x,q]^{W}[\pt]$, we write
\begin{equation}\label{eq:dividend}
\prod_{m=n-K_{l-1}+1}^{n-K_l}(\pt+\et_m)\;\widetilde{X}_{l-1}(\pt)-\cq_l\widetilde{X}_{l+1}(\pt)=Q_l(\pt)\widetilde{X}_l(\pt)+R_l(\pt),
\end{equation}
where $R_l(\pt)$ has degree less than $r'_l$.
We first show that the coefficients of $R_l(\pt)$ lie in $J_{q,T}$. For $1\leq j\leq r'_l$, since $\widetilde{X}_l(-x_{lj})=0$,
the value $R_l(-x_{lj})$ equals the value of the left side of \eqref{eq:dividend} at $\pt=-x_{lj}$. Up to sign, this is the
generator \eqref{eq:gk-generator-T} for $i=l$, because $\cq_l=(-1)^{r_{l-1}-r_l+1}q_l$ and $r'_{l-1}-r'_l=r_{l-1}-r_l-k_{l-1}$.
By Lagrange interpolation at the $r'_l$ points $-x_{lj}$ we have
\[
R_l(\pt)=\sum_{j=1}^{r'_l}R_l(-x_{lj})\prod_{j'\neq j}\frac{\pt+x_{lj'}}{x_{lj'}-x_{lj}}.
\]
Each denominator divides $\omega$, so $\omega$ times each coefficient of $R_l(\pt)$ is a combination of the
$R_l(-x_{lj})$ with coefficients in $\ZZ[x]$, and therefore lies in $J^{\mathrm{ab}}_{q,T}$, as claimed.

Since $\delta_l>0$, the quotient $Q_l(\pt)$ is monic of degree
$r_{l-1}-r_l$, so there is a homomorphism $\psi$ with
\[
\psi(\Sigma_{l-1}(\pt))=Q_l(\pt)\text{ and }\psi(E_\rho(\pt,\et))=X_\rho.
\]
Multiplying \eqref{eq:dividend} by $\prod_{m=n-K_l+1}^{n}(\pt+\et_m)$, since the
coefficients of $R_l(\pt)$ lie in $J_{q,T}$, we obtain \eqref{eq:E-recursion-T} with $X_j$ in place of $E_j(\pt,\et)$ and
$Q_l(\pt)$ in place of $\Sigma_{l-1}(\pt)$. Since $E_{\rho+1}(\pt,\et)=X_{\rho+1}=1$, it follows that $\psi(E_l(\pt,\et))=X_l$ for
$0\leq l\leq\rho$, and the second assertion follows from \eqref{eq:e-tilde-T} by induction on $a$.
\end{proof}

\begin{proof}[Proof of Theorem~\ref{thm:A}]
Let $\psi$ be the homomorphism of Lemma~\ref{lem:psi-chern}. Since $x_{0p}=\et_p$, it sends $e^q_a(n,\et)$ to
$e_a(\et_1,\dots,\et_n)$. We
have $\psi(\tilde{e}^q_a(r_l,\et))=e_a(x_l)$ for $1\leq l\leq\rho$, which is $0$ for $a>r'_l$. Therefore $\psi$ vanishes on
$I^{q,\bk}_T$. The homomorphism $\Lambda[x,q]^{W}/J_{q,T}\to\QH^*_T(\Xk)$ induced by Theorem~\ref{thm:gk-T} sends
$e_a(x_l)$ to $c^T_a(W_l)$, and $c^T_a(W_0)=e_a(\et_1,\dots,\et_{n-K_1})$, so by \eqref{eq:cV} the composition
\[
\Lambda[q][\sigma]\xrightarrow{\ \psi\ }\Lambda[x,q]^{W}/J_{q,T}\longrightarrow\QH^*_T(\Xk)
\]
induces a homomorphism $\Lambda[q][\sigma]/I^{q,\bk}_T\to\QH^*_T(\Xk)$ that sends $\tilde{e}^q_a(r_l,\et)$ to
$c^T_a(W_l)$ and $e^q_a(r_l,\et)$ to $c^T_a(V_l)$.

It remains to show that this homomorphism is an isomorphism. Since $\QH^*_T(\Xk)$ is a free $\Lambda[q]$-module, by the
graded Nakayama lemma (cf.\ \cite[Proposition~2.2]{ST}) it suffices to show that it is an isomorphism when $\et$ and $q$
are set to zero. When $\et$ is set to zero, $I^{q,\bk}_T$ becomes $I^{q,\bk}$ by \eqref{eq:e-tilde-T}. By the recursion \eqref{eq:modified-quantum-recursion} for
$l=\rho,\rho-1,\dots,1$, the ideal $I^{q,\bk}$ contains every $e^q_a(r_l)$ with $a>r'_l$, and therefore every $e^q_a(n)$ with $a\geq1$.
Writing $\sigma^l_m=e_m(y_{r_{l+1}+1},\dots,y_{r_l})$ for $0\leq l\leq\rho$, by the recursion
\eqref{eq:modified-quantum-recursion} we have
\begin{equation}\label{eq:q-zero}
e^q_a(r_l)=e_a(y_1,\dots,y_{r_l})
\end{equation}
when $q$ is set to zero. Thus, when $q$ is set to zero and $y_j$ is the variable $x_{n+1-j}$ of \cite{GR}, $I^{q,\bk}$
becomes the ideal of \cite[Theorem~3.1]{GR} (see also \cite{RWY}).
Therefore, when $\et$ and $q$ are set to zero, this homomorphism is the isomorphism of \cite[Theorem~3.1]{GR} onto
$\HH^*(\Xk)$, in which $e_a(y_1,\dots,y_{r_l})$ corresponds to $c_a(V_l)$.

When $\et$ is set to zero, $\QH^*_T(\Xk)$ becomes $\QH^*(\Xk)$, which proves the statements for $\QH^*(\Xk)$.
\end{proof}

From the proof of Theorem~\ref{thm:A}, we also obtain the following $T$-equivariant version of \eqref{eq:gk}.

\begin{corollary}\label{cor:gk-iso}
There is an isomorphism of graded $\Lambda[q]$-algebras
\[
\Lambda[x,q]^{W}/J_{q,T}\;\cong\;\QH^*_T(\Xk).
\]
\end{corollary}

\begin{proof}
The image of $\psi$ contains the $e_a(x_l)$ with $1\leq l\leq\rho$, which generate the $\Lambda[q]$-algebra
$\Lambda[x,q]^{W}$, so $\psi$ is surjective. Since the isomorphism of Theorem~\ref{thm:A} factors through $\psi$, the
homomorphism $\Lambda[x,q]^{W}/J_{q,T}\to\QH^*_T(\Xk)$ induced by Theorem~\ref{thm:gk-T} is an isomorphism.
\end{proof}

\begin{example}\label{ex:run-elem}
Recall from Example~\ref{ex:run} that for $\Fl(7;5,4,2)$ with $\bk=(2,2,0)$ we have $\br'=(1,2,2)$. Here $\delta=(1,1,4)$,
$\cq_1=-q_1$, $\cq_2=q_2$ and $\cq_3=-q_3$.
Starting from $e^q_a(2)=\sigma^3_a$, we obtain the following by \eqref{eq:modified-quantum-recursion}.
\begin{center}
\renewcommand{\arraystretch}{1.25}
\begin{tabular}{r@{${}={}$}l|r@{${}={}$}l}
\multicolumn{2}{c|}{$e^q_a(r_l)$, $a\leq r'_l$} & \multicolumn{2}{c}{generators of $I^{q,\bk}$}\\ \hline
$e^q_1(4)$ & $\sigma^3_1+\sigma^2_1$ & $e^q_3(4)$ & $\sigma^2_1\sigma^3_2+\sigma^2_2\sigma^3_1$\\
$e^q_2(4)$ & $\sigma^3_2+\sigma^2_1\sigma^3_1+\sigma^2_2$ & $e^q_4(4)$ & $\sigma^2_2\sigma^3_2-q_3$\\
$e^q_1(5)$ & $e^q_1(4)+\sigma^1_1+q_2$ & $e^q_2(5)$ & $e^q_2(4)+\sigma^1_1e^q_1(4)+q_2\sigma^3_1$\\
 \multicolumn{2}{c|}{} & $e^q_3(5)$ & $e^q_3(4)+\sigma^1_1e^q_2(4)+q_2\sigma^3_2$\\
 \multicolumn{2}{c|}{} & $e^q_1(7)$ & $e^q_1(5)+\sigma^0_1-q_1$\\
 \multicolumn{2}{c|}{} & $e^q_2(7)$ & $e^q_2(5)+\sigma^0_1e^q_1(5)+\sigma^0_2-q_1e^q_1(4)$\\
 \multicolumn{2}{c|}{} & $e^q_3(7)$ & $e^q_3(5)+\sigma^0_1e^q_2(5)+\sigma^0_2e^q_1(5)-q_1e^q_2(4)$
\end{tabular}
\end{center}
\end{example}

\begin{example}\label{ex:p1}
For $\Fl(3;2)$ with $\bk=(1)$, $\Xk$ is the Schubert variety corresponding to the permutation $w_{\bk}=[13|2]$, defined by $U_1\subset F_2$, where $\dim U_1=1$, so that $\Xk\cong\mathbb{P}^1$. Here
$r'_1=1$, $\delta_1=2$ and $\cq_1=q_1$.
By the recursion \eqref{eq:recursion-T} and the definition of $\tilde{e}^q_a(r_l,\et)$ in \eqref{eq:e-tilde-T},
the generators of $I^{q,\bk}_T$ in Theorem~\ref{thm:A} give the relations
\begin{align*}
\sigma^1_1+\sigma^0_1&=\et_1+\et_2+\et_3,\\
\sigma^1_2+\sigma^0_1\sigma^1_1+q_1&=\et_1\et_2+\et_1\et_3+\et_2\et_3,\\
\tilde{e}^q_2(2,\et)=\sigma^1_2-\et_3\sigma^1_1+\et_3^2&=0.
\end{align*}
Writing $x_{11}:=\tilde{e}^q_1(2,\et)=\sigma^1_1-\et_3$, which corresponds to
$c^T_1(W_1)$, we obtain
\[
\QH^*_T(\Xk)\cong\Lambda[q_1][x_{11}]\big/\left\langle(x_{11}-\et_1)(x_{11}-\et_2)-q_1\right\rangle.
\]
\end{example}

\begin{example}\label{ex:lsxy-T}
Consider the complete flag variety $\Fl(n):=\Fl(n;n-1,\dots,1)$ with $n\geq3$ and $\bk=(1,0,\dots,0)$.
Then $\Xk$ is the Schubert variety corresponding
to the permutation $w_{\bk}=s_{n-1}$, defined by $U_1\subset F_{n-1}$, where $s_j=(j,j+1)$. By Remark~\ref{rem:duality}, it is
isomorphic to the Schubert variety $\Omega'_{s_1}$ of $\Fl(n)$, defined by $F_1\subset U_{n-1}$. This is the
divisor $X_{w_0s_{n-1}}$ of Li, Song, Xiong, and Yang \cite{LSXY}, where $w_0$ is the longest element of $S_n$.
By Theorem~\ref{thm:A}, we obtain an equivariant version of their presentation,
\[
\QH^*_T(\Xk)\cong\Lambda[q][\sigma]\big/\left\langle e^q_a(n,\et)-e_a(\et_1,\dots,\et_n),\ \tilde{e}^q_{n-1}(n-1,\et):
1\leq a\leq n-1\right\rangle,
\]
where $\tilde{e}^q_{n-1}(n-1,\et)=\sum_ae^q_a(n-1)(-\et_n)^{n-1-a}$, and the $e^q_a(n-1)$ are the quantum elementary polynomials
for $\Fl(n-1)$, since $k_l=0$ for $l\geq2$.
When $\et$ is set to zero, these generators
become the $e^q_a(n)$ and $e^q_{n-1}(n-1)$ (see Example~\ref{ex:lsxy-column}).
(For the restrictions to $\Xk$ of the Schubert classes, see Example~\ref{ex:lsxy-giambelli}; for the homomorphism of
\cite[Theorem~1.7]{LSXY}, see Remark~\ref{rem:lsxy-lefschetz}.)
\end{example}

\section{The proof of Theorem~\ref{thm:B}}
\label{sec:matrix}

We first state a fact about polynomials over a commutative ring (cf.\ \cite[p.~411]{Wi}), which we use to prove
Theorem~\ref{thm:B}. To keep our paper self-contained, we include its short proof.

\begin{lemma}\label{lem:expansion-matrix}
Let $A$ be a commutative ring, let $Z_0,\dots,Z_n\in A[\pt]$ with $Z_j$ monic of degree $j$, and let $a_{ij}\in A$ be the
unique elements with
\[
Z_j=\pt\cdot Z_{j-1}+\sum_{i\leq j}a_{ij}Z_{i-1}
\]
for $1\leq j\leq n$. Set $a_{j+1,j}:=-1$ for $j<n$ and $a_{ij}:=0$ for $i>j+1$. Then for $0\leq j\leq n$, the determinant of the top-left
$j\times j$ submatrix of $(a_{ij})+\pt\Id$ is $Z_j$.
\end{lemma}

\begin{proof}
We induct on $j$. For $j=0$, both sides are $1$. For $j\geq1$, we expand the determinant along its last column.
Deleting row $i\leq j$ and column $j$ leaves a block-triangular matrix whose diagonal blocks are the top-left
$(i-1)\times(i-1)$ submatrix and a triangular matrix of size $j-i$ with diagonal entries $-1$. By the induction
hypothesis, its determinant is $(-1)^{j-i}Z_{i-1}$, so the cofactor of the entry in position $(i,j)$ is
$(-1)^{i+j}(-1)^{j-i}Z_{i-1}=Z_{i-1}$. Therefore the determinant is
\[
(\pt+a_{jj})Z_{j-1}+\sum_{i<j}a_{ij}Z_{i-1},
\]
which is $Z_j$ by hypothesis.
\end{proof}

For $0\leq l\leq\rho$ and $0\leq s<r_l-r_{l+1}$, the polynomials $\pt^{s}E_{l+1}$, with $E_{l+1}$ as in \eqref{eq:E-def}, are monic of degree $r_{l+1}+s$:
\begin{equation}\label{eq:basis}
\underbrace{E_{\rho+1},\ \dots,\ \pt^{r_\rho-1}E_{\rho+1}}_{I_\rho},\quad
\underbrace{E_\rho,\ \dots,\ \pt^{r_{\rho-1}-r_\rho-1}E_\rho}_{I_{\rho-1}},\quad\dots,\quad
\underbrace{E_1,\ \dots,\ \pt^{r_0-r_1-1}E_1}_{I_0}.
\end{equation}
Their degrees are $0,1,\dots,n-1$, so they form a basis of the polynomials of degree less than $n$. Here $I_l=\{r_{l+1}+1,\dots,r_l\}$, as in the introduction.
To prove Theorem~\ref{thm:B}, we write each $E_{i-1}$ with $1\leq i\leq\rho+1$ as $\pt^{r_{i-1}-r_i}E_i$ plus a
combination of the polynomials \eqref{eq:basis}.

When $\et$ is set to zero, the identity
\eqref{eq:E-recursion-T} becomes, for $1\leq l\leq\rho$,
\begin{equation}\label{eq:E-recursion}
E_{l-1}=\Sigma_{l-1}E_l+\cq_l\pt^{k_l}E_{l+1},
\end{equation}
where $\Sigma_l=\sum_{m=0}^{r_l-r_{l+1}}\sigma^l_m\pt^{r_l-r_{l+1}-m}$ as in Section~\ref{sec:presentation}, and
$E_\rho=\Sigma_\rho$ by definition. For $1\leq i\leq\rho$, the term $\Sigma_{i-1}E_i$ in \eqref{eq:E-recursion} for
$l=i$ is $\pt^{r_{i-1}-r_i}E_i$ plus a combination of the polynomials $\pt^{s}E_i$ of \eqref{eq:basis}, so it remains to expand $\pt^{k_i}E_{i+1}$, whose degree
$r_{i+1}+k_i$ is less than $r_{i-1}$ by condition \eqref{eq:hypothesis-k}. We do so by dividing by
$E_i,E_{i+1},\dots,E_\rho$ (Proposition~\ref{prop:column}). For polynomials $f$ and $g$ in $\pt$ with $g$ monic,
we write $[f/g]_{\geq0}$ for the quotient of $f$ by $g$. Let $H^{i,i-1}:=1$, and for $1\leq i\leq l\leq\rho$ let
\begin{equation}\label{eq:H-def}
\begin{aligned}
H^{il}&:=\left[\pt^{k_l}H^{i,l-1}E_{l+1}/E_l\right]_{\geq0},\\
R^{il}&:=\pt^{k_l}H^{i,l-1}E_{l+1}-H^{il}E_l,\\
\Delta^{il}&:=\left[R^{il}/E_{l+1}\right]_{\geq0}.
\end{aligned}
\end{equation}
Here $R^{il}$ is the remainder of a division by $E_l$, so it has degree less than $r_l$, and $\Delta^{il}$ has
degree less than $r_l-r_{l+1}$. For $1\leq i\leq l\leq\rho$ we set
$\cq_{il}:=(-1)^{r_{i-1}-r_l+1}q_i\cdots q_l$, so that $\cq_{ii}=\cq_i$.

\begin{proposition}\label{prop:column}
For $1\leq i\leq\rho$, we have
\begin{equation}\label{eq:column-expansion}
E_{i-1}=\left(\Sigma_{i-1}+\cq_iH^{ii}\right)E_i+\underbrace{\cq_{ii}\Delta^{ii}E_{i+1}
+\underbrace{\cq_{i,i+1}\Delta^{i,i+1}E_{i+2}+\cdots+\cq_{i\rho}\Delta^{i\rho}}_{\cq_{i,i+1}R^{i,i+1}}}_{\cq_{ii}R^{ii}},
\end{equation}
where, for $i\leq m\leq\rho$, the terms $\cq_{il}\Delta^{il}E_{l+1}$ with $l\geq m$ sum to $\cq_{im}R^{im}$. Moreover,
\begin{equation}\label{eq:R-def}
\Delta^{il}=\pt^{k_l}H^{i,l-1}-\Sigma_lH^{il}-\cq_{l+1}H^{i,l+1},
\end{equation}
where the term $\cq_{l+1}H^{i,l+1}$ is $0$ for $l=\rho$.
\end{proposition}

\begin{proof}
By the definition of $R^{il}$ and the identity \eqref{eq:E-recursion} for $l+1$, we have
\[
R^{il}=\left(\pt^{k_l}H^{i,l-1}-\Sigma_lH^{il}\right)E_{l+1}-\cq_{l+1}\pt^{k_{l+1}}H^{il}E_{l+2}.
\]
By the definition of $R^{i,l+1}$, it follows that
\begin{equation}\label{eq:remainder-step}
R^{il}=\left(\pt^{k_l}H^{i,l-1}-\Sigma_lH^{il}-\cq_{l+1}H^{i,l+1}\right)E_{l+1}-\cq_{l+1}R^{i,l+1}.
\end{equation}
When $l=\rho$, we use $E_\rho=\Sigma_\rho$ in place of \eqref{eq:E-recursion}, and the terms with $\cq_{l+1}$ are $0$.
Since $R^{i,l+1}$ has degree less than $r_{l+1}$, the coefficient
of $E_{l+1}$ is $\Delta^{il}$, which proves \eqref{eq:R-def}.

For $i\leq m\leq\rho$, we multiply
\eqref{eq:remainder-step} by $\cq_{il}$ and sum over $m\leq l\leq\rho$. Since
$\cq_{il}\cq_{l+1}=-\cq_{i,l+1}$, the terms $\cq_{il}R^{il}$ with $l>m$ cancel, and we obtain
\[
\cq_{im}R^{im}=\sum_{l=m}^{\rho}\cq_{il}\Delta^{il}E_{l+1}.
\]
Since $R^{ii}=\pt^{k_i}E_{i+1}-H^{ii}E_i$, the identity
\eqref{eq:column-expansion} follows from the case $m=i$ and \eqref{eq:E-recursion} for $l=i$.
\end{proof}

We write $\Delta^{il}_v$ for the coefficient of $\pt^{r_l-r_{l+1}-v}$ in $\Delta^{il}$. We define the matrix $M^{q,\bk}$ of the introduction to be the $n\times n$ matrix whose column $r_{i-1}$ is,
for $1\leq i\leq\rho$,
\begin{equation}\label{eq:column}
\left(\begin{array}{c}
\cq_{i\rho}\Delta^{i\rho}\\ \vdots\\ \cq_{ii}\Delta^{ii}\\ 0
\end{array}\right)
\begin{array}{l}
I_\rho\\ \vdots\\ I_i\\ I_{i-1}\cup\cdots\cup I_0
\end{array}
\end{equation}
and whose other columns are zero, where the entries $\cq_{il}\Delta^{il}$ in the rows $I_l$ are $\cq_{il}\Delta^{il}_{r_l-r_{l+1}}$, \dots, $\cq_{il}\Delta^{il}_1$, from top to bottom.

\begin{proof}[Proof of Theorem~\ref{thm:B}]
We apply Lemma~\ref{lem:expansion-matrix} with $Z_0,\dots,Z_{n-1}$ the polynomials \eqref{eq:basis} and $Z_n:=E_0$.
Since the coefficient of $Z_{j-1}$ is in row $j$, the coefficients of the $\pt^{s}E_{l+1}=Z_{r_{l+1}+s}$ are in the rows $I_l$.
Each $Z_j$ with $j\geq1$ is $\pt Z_{j-1}$, except the $E_{i-1}$ with $1\leq i\leq\rho+1$, so it suffices to show that, for $1\leq i\leq\rho+1$, column $r_{i-1}$ of
$M^{\tilde{\sigma}}+M^{q,\bk}$ consists of the coefficients of $E_{i-1}-\pt^{r_{i-1}-r_i}E_i$ in the basis
\eqref{eq:basis}.

For $i=\rho+1$, the polynomial $E_\rho-\pt^{r_\rho}E_{\rho+1}$ is $\Sigma_\rho-\pt^{r_\rho}$, whose coefficients are the $\sigma^\rho_v=\tilde{\sigma}^\rho_v$ in the rows $I_\rho$. For $i\leq\rho$, by \eqref{eq:column-expansion} and the degree bounds on $R^{ii}$ and the $\Delta^{il}$, we have
\[
\Sigma_{i-1}+\cq_iH^{ii}=\widetilde{\Sigma}_{i-1},
\]
and the coefficients of $E_{i-1}-\pt^{r_{i-1}-r_i}E_i$ are
the $\tilde{\sigma}^{i-1}_v$ with $1\leq v\leq r_{i-1}-r_i$ in the rows $I_{i-1}$ and the $\cq_{il}\Delta^{il}_v$ in the
rows $I_l$ for $l\geq i$. These are the last column of the block
$\widetilde{D}^{i-1}$ of $M^{\tilde{\sigma}}$ and the entries \eqref{eq:column} of $M^{q,\bk}$, as desired.
\end{proof}

\begin{example}\label{ex:7542-matrix}
We illustrate the proof of Theorem~\ref{thm:B} for $\Fl(7;5,4,2)$ with $\bk=(2,2,0)$, as in Examples~\ref{ex:run}
and~\ref{ex:run-elem}. The sets $I_l$ are
$I_3=\{1,2\}$, $I_2=\{3,4\}$, $I_1=\{5\}$ and
$I_0=\{6,7\}$. The polynomials \eqref{eq:basis} are $1$, $\pt$, $E_3$, $\pt E_3$, $E_2$, $E_1$, $\pt E_1$, and the identities \eqref{eq:E-recursion} are
\[
\left\{\begin{aligned}
E_0&=(\pt^2+\sigma^0_1\pt+\sigma^0_2)E_1-q_1\pt^2E_2,\\
E_1&=(\pt+\sigma^1_1)E_2+q_2\pt^2E_3,\\
E_2&=(\pt^2+\sigma^2_1\pt+\sigma^2_2)E_3-q_3,\\
E_3&=\pt^2+\sigma^3_1\pt+\sigma^3_2 .
\end{aligned}\right.
\]
To find column $7$, we expand $E_0$ as in \eqref{eq:column-expansion}. By \eqref{eq:H-def}, using the $e^q_1(r_l)$ of
Example~\ref{ex:run-elem}, we obtain
\begin{align*}
H^{11}&=\left[\pt^2E_2/E_1\right]_{\geq0}=\pt-(\sigma^1_1+q_2),\\
H^{12}&=\left[\pt^2H^{11}E_3/E_2\right]_{\geq0}=\pt-(\sigma^1_1+q_2+\sigma^2_1),\\
H^{13}&=\left[H^{12}/E_3\right]_{\geq0}=0,
\end{align*}
and therefore, by \eqref{eq:R-def},
\begin{align*}
\Delta^{11}&=(\sigma^1_1+q_2)^2+q_2\sigma^2_1,\\
\Delta^{12}&=\left((\sigma^2_1)^2-\sigma^2_2+(\sigma^1_1+q_2)\sigma^2_1\right)\pt+\sigma^2_2\left(\sigma^1_1+q_2+\sigma^2_1\right),\\
\Delta^{13}&=H^{12}=\pt-(\sigma^1_1+q_2+\sigma^2_1).
\end{align*}
Since $\cq_{11}=-q_1$, $\cq_{12}=q_1q_2$ and $\cq_{13}=q_1q_2q_3$, we obtain
\[
E_0=\left(\Sigma_0-q_1H^{11}\right)E_1-q_1\Delta^{11}E_2+q_1q_2\Delta^{12}E_3+q_1q_2q_3\Delta^{13},
\]
so column $7$ is $q_1q_2q_3\Delta^{13}$, $q_1q_2\Delta^{12}$ and $-q_1\Delta^{11}$ in the rows $I_3$, $I_2$ and $I_1$, as in \eqref{eq:column}.
Its entries in the rows $I_0$ are the coefficients $\tilde{\sigma}^0_1=\sigma^0_1-q_1$ and
$\tilde{\sigma}^0_2=\sigma^0_2+q_1(\sigma^1_1+q_2)$ of $\widetilde{\Sigma}_0=\Sigma_0-q_1H^{11}$.
For $i=2$ and $i=3$ we find in the same way $H^{22}=1$, $H^{23}=H^{33}=0$, $\Delta^{22}=-\sigma^2_1\pt-\sigma^2_2$ and
$\Delta^{23}=\Delta^{33}=1$, with $\cq_{22}=q_2$, $\cq_{23}=q_2q_3$ and $\cq_{33}=-q_3$. These give columns $5$ and $4$. The
matrix $\widetilde{M}$ is therefore
\[
\renewcommand{\arraystretch}{1.25}
\left(\begin{array}{cc|cc|c|cc}
0 & \sigma^3_2 & 0 & -q_3 & q_2q_3 & 0 & -q_1q_2q_3\left(\sigma^1_1+q_2+\sigma^2_1\right)\\
-1 & \sigma^3_1 & 0 & 0 & 0 & 0 & q_1q_2q_3\\
\hline
0 & -1 & 0 & \sigma^2_2 & -q_2\sigma^2_2 & 0 & q_1q_2\sigma^2_2\left(\sigma^1_1+q_2+\sigma^2_1\right)\\
0 & 0 & -1 & \sigma^2_1 & -q_2\sigma^2_1 & 0 & q_1q_2\left((\sigma^2_1)^2-\sigma^2_2+(\sigma^1_1+q_2)\sigma^2_1\right)\\
\hline
0 & 0 & 0 & -1 & \sigma^1_1+q_2 & 0 & -q_1\left((\sigma^1_1+q_2)^2+q_2\sigma^2_1\right)\\
\hline
0 & 0 & 0 & 0 & -1 & 0 & \sigma^0_2+q_1(\sigma^1_1+q_2)\\
0 & 0 & 0 & 0 & 0 & -1 & \sigma^0_1-q_1
\end{array}\right),
\]
and $\det(\widetilde{M}+\pt\Id)=E_0$, which is $\pt^7$ modulo the relations of Example~\ref{ex:run-elem}.
\end{example}

\section{Columns of $\widetilde{M}$ when $\br'$ is weakly decreasing}
\label{sec:entries}

Let $M:=\widetilde{M}|_{q=0}$, write $\widetilde{M}_{\bullet j}$ and $M_{\bullet j}$ for column $j$ of
$\widetilde{M}$ and $M$, and let $\be_a$ be the column vector with $1$ in entry $a$ and $0$ elsewhere.

\begin{lemma}\label{lem:monotone-step}
Let $1\leq j\leq\rho$ with $r'_{j+1}\leq r'_j$, and let $a=r_{j+1}+k_j+1$. Then
\[
\widetilde{M}_{\bullet r_{j-1}}=M_{\bullet r_{j-1}}+
\begin{cases}
\cq_j\be_a & \text{if } r'_{j+1}<r'_j,\\
-\cq_j\widetilde{M}_{\bullet r_j} & \text{if } r'_{j+1}=r'_j.
\end{cases}
\]
\end{lemma}

\begin{proof}
By the identity \eqref{eq:E-recursion} for $l=j$ and the proof of Theorem~\ref{thm:B},
$\widetilde{M}_{\bullet r_{j-1}}-M_{\bullet r_{j-1}}$ is $\cq_j$ times the column of coefficients of $\pt^{k_j}E_{j+1}$ in
the basis \eqref{eq:basis}. If $r'_{j+1}<r'_j$, then $k_j<r_j-r_{j+1}$, so $\pt^{k_j}E_{j+1}$ is the element of
\eqref{eq:basis} in row $a$. If $r'_{j+1}=r'_j$, then $k_j=r_j-r_{j+1}$, so $\pt^{k_j}E_{j+1}$ is $\pt$ times the element of \eqref{eq:basis} in row $r_j$,
and by Lemma~\ref{lem:expansion-matrix} its column of coefficients is $-\widetilde{M}_{\bullet r_j}$.
\end{proof}

When $\bk=\mathbf{0}$, the first case holds for every $j$, with $a=r_{j+1}+1$, and $\widetilde{M}$ is the matrix of \cite[(3)]{AC}.

We obtain the following closed formula.

\begin{proposition}\label{prop:monotone-columns}
Let $1\leq i\leq m\leq\rho$ with $r'_i=\dots=r'_m>r'_{m+1}$, and let $a=r_{m+1}+k_m+1$. Then
\[
\widetilde{M}_{\bullet r_{i-1}}=M_{\bullet r_{i-1}}-\sum_{l=i}^{m-1}\cq_{il}M_{\bullet r_l}+\cq_{im}\be_a.
\]
\end{proposition}

\begin{proof}
Apply Lemma~\ref{lem:monotone-step} for $j=i,\dots,m$, and use $\cq_{il}\cq_{l+1}=-\cq_{i,l+1}$.
\end{proof}

When $\br'$ is weakly decreasing, every $i$ satisfies the hypothesis of Proposition~\ref{prop:monotone-columns} for some $m$,
and the remaining columns of $\widetilde{M}$ are those of $M$.

\begin{example}
Consider $\Fl(6;5,2,1)$ with $\bk=(3,1,0)$.
Then $\br'=(1,1,1)$, so the hypothesis of Proposition~\ref{prop:monotone-columns} holds with $m=3$ for $i=1,2,3$, and $\cq_i=q_i$.
The matrix $\widetilde{M}$, whose rows correspond to the polynomials $1,E_3,E_2,\pt E_2,\pt^2E_2,E_1$ of the basis \eqref{eq:basis}, is the following:
\[
\begin{pNiceArray}{c|c|ccc|c}[last-col,cell-space-limits=2pt,code-for-last-col=\quad]
\sigma^3_1 & q_3 & 0&0&-q_2q_3 & q_1q_2q_3 & 1\\
\hline
-1 & \sigma^2_1 & 0&0&-q_2\sigma^2_1 & q_1q_2\sigma^2_1 & E_3\\
\hline
0 & -1 & 0&0&\sigma^1_3+q_2 & -q_1(\sigma^1_3+q_2) & E_2\\
0 & 0 & -1&0&\sigma^1_2 & -q_1\sigma^1_2 & \pt E_2\\
0 & 0 & 0&-1&\sigma^1_1 & -q_1\sigma^1_1 & \pt^2E_2\\
\hline
0 & 0 & 0&0&-1 & \sigma^0_1+q_1 & E_1
\end{pNiceArray}
\]
By Proposition~\ref{prop:monotone-columns}, its columns $2$, $5$ and $6$ are
\begin{align*}
\widetilde{M}_{\bullet 2}&=M_{\bullet 2}+q_3\be_1,\\
\widetilde{M}_{\bullet 5}&=M_{\bullet 5}-q_2M_{\bullet 2}-q_2q_3\be_1,\\
\widetilde{M}_{\bullet 6}&=M_{\bullet 6}-q_1M_{\bullet 5}+q_1q_2M_{\bullet 2}+q_1q_2q_3\be_1.
\end{align*}
By Theorem~\ref{thm:B}, the polynomials $\det(\widetilde{M}_l+\pt\Id)$ are the $E_l$, which are given recursively by \eqref{eq:E-recursion}:
\[
\left\{\begin{aligned}
E_0&=(\pt+\sigma^0_1)E_1+q_1\pt^3E_2,\\
E_1&=(\pt^3+\sigma^1_1\pt^2+\sigma^1_2\pt+\sigma^1_3)E_2+q_2\pt E_3,\\
E_2&=(\pt+\sigma^2_1)E_3+q_3,\\
E_3&=\pt+\sigma^3_1 .
\end{aligned}\right.
\]
\end{example}

For the variety of Example~\ref{ex:7542-matrix} we have $\br'=(1,2,2)$, which is not weakly decreasing. The hypothesis of
Proposition~\ref{prop:monotone-columns} holds for $i=2$ and $i=3$, with $m=3$, so
$\widetilde{M}_{\bullet 4}=M_{\bullet 4}-q_3\be_1$ and $\widetilde{M}_{\bullet 5}=M_{\bullet 5}-q_2M_{\bullet 4}+q_2q_3\be_1$.

\begin{example}\label{ex:lsxy-column}
For the divisor of Example~\ref{ex:lsxy-T}, every $I_l$ has one element, $\cq_i=q_i$, $r'_1=n-2$ and $r'_i=n-i$ for $i\geq2$, so by
Proposition~\ref{prop:monotone-columns},
\[
\widetilde{M}=
\begin{pmatrix}
\sigma^{n-1}_1 & q_{n-1} & & & \\
-1 & \ddots & \ddots & & \\
 & \ddots & \sigma^2_1 & q_2 & -q_1q_2\\
 & & -1 & \sigma^1_1 & -q_1\sigma^1_1\\
 & & & -1 & \sigma^0_1+q_1
\end{pmatrix}.
\]
Under the substitution $x^{\mathrm{LSXY}}_i=\sigma^{n-i}_1$ and $q^{\mathrm{LSXY}}_i=q_{n-i}$ for $1\leq i\leq n-1$, and
$x^{\mathrm{LSXY}}_n=\sigma^{0}_1+q_1$, this is the matrix $M_{X_{w_0s_{n-1}}}$ of \cite{LSXY}, whose top-left $(n-1)\times(n-1)$ submatrix is their
$M_{F\ell_{n-1}}$. By Theorem~\ref{thm:A} and Remark~\ref{rem:duality}, $x^{\mathrm{LSXY}}_i$ corresponds to the first Chern class of the
line bundle of \cite[(2.10)]{LSXY}, so under this substitution the isomorphism of Theorem~\ref{thm:A} with $\et$ set
to zero is their isomorphism $\Psi_q$. By Theorem~\ref{thm:B}, the generators of $I^{q,\bk}$ are the relations
$\hat{E}^n_1,\dots,\hat{E}^n_{n-1}$ and $E^{n-1}_{n-1}$ of \cite[Theorem~1.2]{LSXY}, and we obtain an independent proof
of their presentation, which they deduce from the quantum Lefschetz theorem and quantum differential equations.
By the recursion \eqref{eq:modified-quantum-recursion} for $l=1$, their polynomials satisfy
\[
\hat{E}^n_a=E^{n-1}_a+\left(x^{\mathrm{LSXY}}_n-q^{\mathrm{LSXY}}_{n-1}\right)E^{n-1}_{a-1}+q^{\mathrm{LSXY}}_{n-1}E^{n-2}_{a-1}
\]
for $1\leq a\leq n$.
\end{example}

\begin{remark}\label{rem:lsxy-lefschetz}
For the divisor of Example~\ref{ex:lsxy-T}, by Theorem~\ref{thm:A} there is a homomorphism of $\Lambda$-algebras
$\QH^*_T(\Fl(n))\to\QH^*_T(\Xk)$ given by $\sigma^1_1\mapsto\sigma^1_1+q_1$ and $q_1\mapsto q_1(\et_n-\sigma^0_1)$, with the other variables fixed, since by
\eqref{eq:recursion-T} it sends $e^{q,\mathbf{0}}_a(n)$ to $e^{q,\bk}_a(n,\et)$. When $\et$ is set to zero, it
agrees with that of \cite[Theorem~1.7]{LSXY} under the substitution of Example~\ref{ex:lsxy-column}, since their divisor class
$\xi^{s_i}$ is $e^q_1(i)$ \cite[Theorem~1.6]{LSXY}, and the relation $e^q_1(n)=0$ gives
$-\sigma^0_1=\xi^{s_{n-1}}+q_1$.
\end{remark}

\section{Equivariant quantum Schubert polynomials}\label{sec:schubert-poly}

For $w\in S_n$, the Schubert polynomial $\Sch_w(y)$ of Lascoux and Sch\"utzenberger \cite{LS} has a unique expansion
\begin{equation}\label{eq:schubert-expansion}
\Sch_w(y)=\sum a_{m_1\dots m_{n-1}}\prod_{j=1}^{n-1}e_{m_j}(y_1,\dots,y_j)
\end{equation}
over sequences $(m_1,\dots,m_{n-1})$ with $0\leq m_j\leq j$ and $\sum_j m_j=\ell(w)$, where the $a_{m_1\dots m_{n-1}}$ are
integers \cite[(1)]{AC}. The double Schubert polynomial is (see \cite[(10)]{Fu})
\begin{equation}\label{eq:double-schubert}
\Sch_w(y,\et)=\sum_{u,v}(-1)^{\ell(v)}\Sch_u(y)\Sch_v(\et),
\end{equation}
where the sum is over $u,v\in S_n$ with $v^{-1}u=w$ and $\ell(u)+\ell(v)=\ell(w)$.
By \eqref{eq:schubert-expansion}, it has a unique expansion
\[
\Sch_w(y,\et)=\sum a_{m_1\dots m_{n-1}}(\et)\prod_{j=1}^{n-1}e_{m_j}(y_1,\dots,y_j),
\]
where $a_{m_1\dots m_{n-1}}(\et)\in\Lambda$. We define the
\emph{equivariant quantum Schubert polynomial} $\Sch^{q,\bk}_w(\sigma,\et)\in\Lambda[q][\sigma]$ for $\Xk$ by replacing each
$e_m(y_1,\dots,y_j)$ with $e^q_m(r_l,\et)$, where $1\leq l\leq\rho+1$ and $r_l\leq j<r_{l-1}$.
By \eqref{eq:double-schubert}, the same polynomial is obtained by making this replacement in the
expansion \eqref{eq:schubert-expansion} of each $\Sch_u(y)$. When
$\bk=\mathbf{0}$, these are the equivariant quantum Schubert polynomials of \cite{AC}, after reindexing $l$ as $\rho+1-l$.

\begin{remark}\label{rem:cauchy}
In general, $\Sch^{q,\bk}_w(\sigma,\et)$ is not equal to $\sum_{u,v}(-1)^{\ell(v)}\Sch^{q,\bk}_u(\sigma,0)\Sch_v(\et)$,
where the sum is as in \eqref{eq:double-schubert}, since the terms with $\cq_l$ in \eqref{eq:recursion-T} involve the
equivariant Chern classes of the trivial bundles $F_{n-K_{l+1}}/F_{n-K_l}$ of rank $k_l$ (see Example~\ref{ex:toric-4321}).
When $\bk=\mathbf{0}$, this sum is the definition of the equivariant quantum Schubert polynomials in \cite[(4)]{AC}.
\end{remark}

We write $[\Omega_u]^T\in\HH^*_T(\Fl(n;\br))$ for the equivariant class of $\Omega_u$, and $\iota\colon\Xk\to\Fl(n;\br)$
for the inclusion. For $u\in S^{\br}$, let $u^\vee\in S^{\br}$ be obtained from $u$ by replacing each value $j$ by
$n+1-j$ and then arranging the values in positions $r_i+1,\dots,r_{i-1}$ in increasing order, for $1\leq i\leq\rho+1$.
We write $\leq$ for the Bruhat order on $S^{\br}$. From now on we identify
$\Lambda[q][\sigma]/I^{q,\bk}_T$ with $\QH^*_T(\Xk)$ and
$\ZZ[q][\sigma]/I^{q,\bk}$ with $\QH^*(\Xk)$ by the isomorphisms of Theorem~\ref{thm:A}.

We obtain two bases of $\QH^*_T(\Xk)$.
\begin{proposition}\label{prop:basis-T}
The classes $\iota^*[\Omega_u]^T$ with $u\leq w_{\bk}^\vee$ form a $\Lambda[q]$-basis of $\QH^*_T(\Xk)$, and so do the
polynomials $\Sch^{q,\bk}_u(\sigma,\et)$ with $u\leq w_{\bk}^\vee$.
\end{proposition}

\begin{proof}
The classes $\iota^*[\Omega_u]$ with $u\leq w_{\bk}^\vee$ form a $\ZZ$-basis of $\HH^*(\Xk)$ by
Proposition~\ref{prop:schubert} and \cite[Proposition~2.1]{GR}, since $[\Omega_u]$ is dual to $[\Omega_{u^\vee}]$.
For each $u$, the class $\iota^*[\Omega_u]^T$ and the polynomial $\Sch^{q,\bk}_u(\sigma,\et)$ are homogeneous of
degree $\ell(u)$. Since $\QH^*_T(\Xk)$ is a free $\Lambda[q]$-module, by the graded Nakayama lemma it suffices to
show that when $\et$ and $q$ are set to zero both families reduce to this basis. By the proof of Theorem~\ref{thm:A}, $\Sch^{q,\bk}_u(\sigma,\et)$ then becomes the
Schubert polynomial $\Sch_u(y)$ in the variables of \eqref{eq:q-zero} \cite[Proposition~4.3]{Fu}, which represents
$\iota^*[\Omega_u]$ \cite[Section~3]{Fu}.
\end{proof}

\begin{remark}\label{rem:giambelli}
We expect that
\begin{equation}\label{eq:giambelli}
\iota^*[\Omega_u]^T=\Sch^{q,\bk}_u(\sigma,\et)
\end{equation}
for all $\bk$ and all $u\in S^{\br}$.
If \eqref{eq:giambelli} holds, then the structure constants of $\QH^*_T(\Xk)$ with respect to the classes $\iota^*[\Omega_u]^T$
with $u\leq w_{\bk}^\vee$ are the coefficients $c^{w,\dd}_{u,v}\in\Lambda$ in the expansion
\[
\Sch^{q,\bk}_u(\sigma,\et)\Sch^{q,\bk}_v(\sigma,\et)=\sum_{w\leq w_{\bk}^\vee}\sum_{\dd}c^{w,\dd}_{u,v}\bq^{\dd}\Sch^{q,\bk}_w(\sigma,\et)
\]
in $\QH^*_T(\Xk)$. When $q$ is set to zero, \eqref{eq:giambelli} holds by \cite[Theorem~3.7 and Remark~3.8]{Fu}.
\end{remark}

\begin{example}\label{ex:giambelli-flag}
When $\bk=(0,\dots,0,k_\rho)$, the variety $\Xk$, defined by $U_\rho\subset F_{n-k_\rho}$, is isomorphic to
$\Fl(n-k_\rho;\br')$, with tautological quotient bundles $W_l$, and \eqref{eq:giambelli} holds for all $u\in S^{\br}$
by the equivariant quantum Giambelli formula \cite[Theorem~1.1]{AC}.
Indeed, by Theorem~\ref{thm:A} for both varieties, $\tilde{e}^{q,\bk}_a(r_l,\et)$ and $e^{q,\mathbf{0}}_a(r'_l)$ correspond
to $c^T_a(W_l)$, and by \eqref{eq:cV} the Chern roots of $V_l$ are those of $W_l$ together with $\et_{n-k_\rho+1},\dots,\et_n$.
Only the $e_m(y_1,\dots,y_j)$ with $j\geq r_\rho>k_\rho$ occur in the expansion of $\Sch_u(y,\et)$ (see the proof of
\cite[Lemma~3.6]{Fu}). Taking $\et_{n-k_\rho+1},\dots,\et_n$ as the first $k_\rho$ of the variables $y$, the polynomial $\Sch_u(y,\et)$ becomes a
$\Lambda$-linear combination of the double Schubert polynomials for $\Fl(n-k_\rho;\br')$ (see \cite[Lemma~8.4]{AC} with $q$ set to zero), and
\eqref{eq:giambelli} follows from \eqref{eq:e-tilde-T} and \cite[Theorem~1.1]{AC}.

For $\Fl(5;4,3)$ with $\bk=(0,2)$, the variety $\Xk$, defined by $U_2\subset F_3$, is isomorphic to $\Fl(3;2,1)$.
For $u=[123|5|4]$, the divisor $\Omega_u$ is defined by $U_1\subset F_4$, so it is the zero locus of the section of the
line bundle $U_1^*\otimes V/F_4$ given by $U_1\to V\to V/F_4$. Since $c^T_1(V_1)=c^T_1(U_1^*)+\et_1+\dots+\et_5$, by
Theorem~\ref{thm:A} we have
\begin{align*}
\iota^*[\Omega_u]^T&=e^q_1(4,\et)-(\et_1+\et_2+\et_3+\et_4)\\
&=c^T_1(W_1)+\et_4+\et_5-(\et_1+\et_2+\et_3+\et_4)\\
&=\left(c^T_1(W_1)-\et_1-\et_2\right)+\et_5-\et_3,
\end{align*}
where $c^T_1(W_1)-\et_1-\et_2$ is the class of the divisor of $\Xk$ defined by $U_1\subset F_2$.
\end{example}

\begin{example}\label{ex:lsxy-giambelli}
Recall from Example~\ref{ex:lsxy-T} that $X_{(1,0,\dots,0)}\subset\Fl(n)$ is isomorphic to the divisor $X_{w_0s_{n-1}}$ of
\cite{LSXY}. Under the substitution of Example~\ref{ex:lsxy-column}, $\Sch^{q,\bk}_u(\sigma,0)$ is their $\Sch^q_u$ and
$\iota^*[\Omega_u]$ is their $\xi^u$. As in Remark~\ref{rem:giambelli}, we expect $\iota^*[\Omega_u]^T=\Sch^{q,\bk}_u(\sigma,\et)$; when $\et$ is
set to zero, this holds for $u\leq w_0s_{n-1}$ by \cite[Theorem~1.6]{LSXY}.

In $\QH^*_T(\Xk)$, for $n=3$, we have
\[
\Sch^{q,\bk}_{s_2}(\sigma,\et)\Sch^{q,\bk}_{s_2}(\sigma,\et)=(2\et_3-\et_1-\et_2-q_1)\Sch^{q,\bk}_{s_2}(\sigma,\et)+q_1\Sch^{q,\bk}_{s_1}(\sigma,\et)+(\et_3-\et_2)(q_1+\et_1-\et_3).
\]
When $\et$ is set to zero, this product is given by the quantum Chevalley formula of \cite[Theorem~1.3]{LSXY}.
Here $[2|3|1]\not\leq w_0s_2$, and
\[
\Sch^{q,\bk}_{[2|3|1]}(\sigma,\et)=(\et_3-\et_1)\Sch^{q,\bk}_{s_2}(\sigma,\et)+(\et_3-\et_1)(\et_2-\et_3)
\]
in $\QH^*_T(\Xk)$; it is zero when $\et$ is set to zero.
\end{example}

\begin{example}\label{ex:toric-4321}
Consider $\Fl(4;3,2,1)$ with $\bk=(1,1,0)$. Then $\Xk$ is the Schubert variety corresponding to the permutation
$w_{\bk}=[1|4|3|2]$, defined by $U_1\subset F_2$ and $U_2\subset F_3$.
Here $\br'=(1,1,1)$, $\delta=(1,1,2)$, $\cq_i=q_i$ and $w_{\bk}^\vee=[4|1|2|3]$.
By the recursion \eqref{eq:recursion-T},
\begin{align*}
e^q_1(1,\et)&=\sigma^3_1,\\
e^q_1(2,\et)&=\sigma^2_1+\sigma^3_1,\\
e^q_2(2,\et)&=\sigma^2_1\sigma^3_1+q_3,\\
e^q_1(3,\et)&=\sigma^1_1+\sigma^2_1+\sigma^3_1+q_2,\\
e^q_2(3,\et)&=\sigma^1_1(\sigma^2_1+\sigma^3_1)+\sigma^2_1\sigma^3_1+q_3+q_2(\sigma^3_1+\et_4),\\
e^q_3(3,\et)&=\sigma^1_1(\sigma^2_1\sigma^3_1+q_3)+q_2\et_4\sigma^3_1.
\end{align*}
For $w=[1|4|2|3]$, by \eqref{eq:double-schubert} we have
\[
\Sch^{q,\bk}_w(\sigma,\et)=e^q_1(2,\et)e^q_1(3,\et)-e^q_2(3,\et)-e_1(\et_1,\et_2,\et_3)e^q_1(2,\et)+e_2(\et_1,\et_2,\et_3),
\]
and
\begin{align*}
\sum_{u,v}(-1)^{\ell(v)}\Sch^{q,\bk}_u(\sigma,0)\Sch_v(\et)
&=e^q_1(2)e^q_1(3)-e^q_2(3)-e_1(\et_1,\et_2,\et_3)e^q_1(2)+e_2(\et_1,\et_2,\et_3)\\
&=\Sch^{q,\bk}_w(\sigma,\et)+q_2\et_4.
\end{align*}
The polynomials $\Sch^{q,\bk}_u(\sigma,\et)$ with $u\leq w_{\bk}^\vee$ are as follows.
\begin{center}
\renewcommand{\arraystretch}{1.3}\small
\begin{tabular}{c|l}
$u$ & $\Sch^{q,\bk}_u(\sigma,\et)$\\ \hline
$[1|2|3|4]$ & $1$\\
$[1|2|4|3]$ & $\sigma^1_1+\sigma^2_1+\sigma^3_1-(\et_1+\et_2+\et_3)+q_2$\\
$[1|3|2|4]$ & $\sigma^2_1+\sigma^3_1-(\et_1+\et_2)$\\
$[2|1|3|4]$ & $\sigma^3_1-\et_1$\\
$[1|4|2|3]$ & $(\sigma^2_1)^2+\sigma^2_1\sigma^3_1+(\sigma^3_1)^2-(\et_1+\et_2+\et_3)(\sigma^2_1+\sigma^3_1)+e_2(\et_1,\et_2,\et_3)+q_2(\sigma^2_1-\et_4)-q_3$\\
$[2|1|4|3]$ & $(\sigma^3_1-\et_1)\left(\sigma^1_1+\sigma^2_1+\sigma^3_1-(\et_1+\et_2+\et_3)+q_2\right)$\\
$[3|1|2|4]$ & $(\sigma^3_1-\et_1)(\sigma^3_1-\et_2)-q_3$\\
$[4|1|2|3]$ & $(\sigma^3_1-\et_1)(\sigma^3_1-\et_2)(\sigma^3_1-\et_3)-q_3\left(\sigma^2_1+2\sigma^3_1-(\et_1+\et_2+\et_3)\right)-q_2q_3$
\end{tabular}
\end{center}
Since $\Xk$ is toric, we can compute products in $\QH^*_T(\Xk)$ by the mirror theorem \cite{Giv} and the classes
$\iota^*[\Omega_u]^T$ by localization at the $T$-fixed points. We have verified that
$\iota^*[\Omega_u]^T=\Sch^{q,\bk}_u(\sigma,\et)$ for all $u\in S_4$, as expected in Remark~\ref{rem:giambelli}.
\end{example}

\begin{example}\label{ex:run-T}
For $\Fl(7;5,4,2)$ with $\bk=(2,2,0)$, as in Examples~\ref{ex:run} and~\ref{ex:run-elem}, the Schubert
variety $\Omega_u$ with $u=[12|36|4|57]$ is defined by $\dim(U_2\cap F_5)\geq2$.
By \eqref{eq:double-schubert} and the recursion \eqref{eq:recursion-T}, we have
\begin{align*}
\Sch^{q,\bk}_u(\sigma,\et)&=e^q_1(4,\et)e^q_1(5,\et)-e^q_2(5,\et)-e_1(\et)e^q_1(4,\et)+e_2(\et)\\
&=(\sigma^2_1)^2+\sigma^2_1\sigma^3_1+(\sigma^3_1)^2-\sigma^2_2-\sigma^3_2-e_1(\et)(\sigma^2_1+\sigma^3_1)+e_2(\et)+q_2(\sigma^2_1-\et_6-\et_7),
\end{align*}
where $e_a(\et)=e_a(\et_1,\dots,\et_5)$, and $\et_6,\et_7$ are the weights of $V/F_5$.
\end{example}

\end{document}